\documentclass[final,1p,times]{elsarticle}
\usepackage{amssymb}
\usepackage{amsmath}
\usepackage{amsthm}
\usepackage[utf8]{inputenc}
\usepackage{marginnote}
\usepackage{amsfonts}
\usepackage{textcomp}
\usepackage{color,soul}
\usepackage{placeins}
\usepackage{tikz}
\usepackage{makecell}
\usepackage{mathrsfs}
\usepackage{amssymb}
\usepackage{graphicx}
\usepackage{hyperref}
\usepackage[none]{hyphenat}
\usepackage{lipsum}
\newtheorem{theorem}{Theorem}[section]
\newtheorem{proposition}[theorem]{Proposition}
\newtheorem{example}[theorem]{Example}

\newtheorem{corollary}[theorem]{Corollary}
\newtheorem{conjecture}[theorem]{Conjecture}

\theoremstyle{definition}
\newtheorem{definition}[theorem]{Definition}

\allowdisplaybreaks
\journal{}

\begin{document}

\begin{frontmatter}

\title{The Metric Geometry of Carleson Frames}

\author[ucf]{Shankhadeep Mondal}
\ead{shankhadeep.mondal@ucf.edu}

\author[Iowa]{Palle E. T. Jørgensen}
\ead{palle-jorgensen@uiowa.edu}

\address[ucf]{Department of Mathematics,
University of Central Florida,
Orlando, FL 32816, USA}
\address[Iowa]{Department of Mathematics, The University of Iowa, Iowa City, IA 52242-1419, USA}

		\cortext[shan]{Corresponding Author: Shankhadeep Mondal (shankhadeep.mondal@ucf.edu, shankhadeep000@gmail.com)}

\begin{abstract}
Let $F$ be a frame in a separable infinite-dimensional Hilbert
space, and let $\mathcal D_{\mathrm C}(F)$ denote the collection
of its Carleson duals. We investigate the metric and topological
structure of $\mathcal D_{\mathrm C}(F)$ through the interplay
between synthesis operators and the pseudohyperbolic geometry
of their associated zero configurations. We establish norm-closedness
and uniform interpolation bounds and obtain a bi-Lipschitz
correspondence between synthesis-operator distance and
pseudohyperbolic matching distance on norm-bounded families.
We introduce nearly Carleson duals through an
orthogonality defect, establish its quantitative
stability, and construct, for every positive
defect tolerance, a Parseval frame admitting a
nearly Carleson dual but no Carleson dual. We further investigate the metric completeness
and topological rigidity of admissible zero configurations.
Finally, we examine the larger class of interpolating duals
and establish the nowhere density of Carleson duals within this class.
\end{abstract}


\end{frontmatter}

\section{Introduction}

Frame theory provides a natural extension of the concept of
orthonormal bases to redundant systems and occupies an important
position at the interface of pure and applied mathematics.
While orthonormal bases provide unique and minimal representations,
frames allow for redundancy without sacrificing the stability of
reconstruction. This flexibility is particularly valuable in
situations where orthogonality is incompatible with desirable
structural properties, such as symmetry, localization, compact
support, and sampling requirements. Since its origins in
nonharmonic Fourier analysis \cite{DuffinSchaeffer}, frame theory
has developed into a fundamental tool in harmonic analysis,
functional analysis, and signal representation
\cite{Christensen}.

The redundancy inherent in frames is also essential in applications
involving incomplete or corrupted information. In signal processing,
wireless communication, and image reconstruction, the loss or
perturbation of coefficients naturally leads to questions concerning
the stability and robustness of reconstruction. The availability
of multiple dual frames provides additional freedom to impose
structural constraints and optimize reconstruction procedures.
These considerations have motivated extensive investigations of
dual frames, particularly in connection with erasures,
operator representations, and stability
\cite{ChristensenHasannasabRashidi, sali}.

An important direction in contemporary frame theory concerns
systems generated by iterative actions of operators.
Such systems arise naturally in dynamical sampling, where
information about an evolving state is recovered from spatial
and temporal measurements
\cite{AldroubiDavisKrishtal,AldroubiCabrelliMolterTang}.
The study of operator-generated frames brings together
spectral theory, sampling theory, complex analysis, and
the geometry of reproducing kernel Hilbert spaces.
In particular, frames generated by normal operators exhibit
a close relationship between spectral configurations and
interpolation in spaces of analytic functions.

Within this framework, Carleson frames provide a particularly
rich setting in which frame-theoretic reconstruction interacts
with Hardy-space interpolation, Blaschke products, and
shift-invariant subspaces. Requiring a dual frame to possess
a prescribed operator-orbit structure imposes substantial
restrictions on the geometry of its synthesis kernel.
For diagonal orbit frames with interpolating eigenvalues,
the underlying characterization goes back to work on iterative
actions of normal operators \cite{AldroubiNormal},
while the relevant interpolation theory originates with
Carleson and Shapiro--Shields
\cite{Carleson,ShapiroShields}.
In an earlier work \cite{MondalMohapatraStructure},
the existence and structure of Carleson duals of a prescribed
frame were investigated. In particular, their synthesis kernels
were related to Blaschke invariant subspaces, and admissible
zero sets were characterized through evaluation vectors.
The present paper develops a quantitative and geometric theory
of Carleson duals based on these structural results. Its central
question is the following: \emph{to what extent does the
distance between two Carleson dual synthesis operators
determine the distance between their interpolating zero sets,
and conversely?}

Let $F=\{f_k\}_{k\geq 0}$ be a frame for a separable
infinite-dimensional complex Hilbert space $\mathcal H$. We identify $\ell^2(\mathbb N_0)$
with $H^2(\mathbb D)$ and write $U_F:\mathcal H\to H^2(\mathbb D)$
for its analysis operator. A Carleson dual of $F$ is a dual frame
$G=\{D^kg\}_{k\geq0}$ for which $D$ is diagonal with respect to an
orthonormal basis, its eigenvalues form a Carleson interpolating
sequence $Z_G\subset\mathbb D$, and its orbit coefficients satisfy
the usual normalized bounds. We denote the family of such duals by
$\mathcal D_{\mathrm C}(F)$ and the synthesis operator of $G$ by $T_G$.
The associated Blaschke product $B_{Z_G}$ satisfies
$\ker T_G=B_{Z_G}H^2(\mathbb D)$; see
\cite{MondalMohapatraStructure,Beurling}. Thus each dual carries a
zero configuration, but this structural correspondence alone gives
no quantitative comparison of distances.

For two interpolating zero configurations $Z=\{z_j\}_{j\geq0}$ and
$W=\{w_j\}_{j\geq0}$, regarded without a preferred enumeration, set
\[
 d_{\mathrm{match}}(Z,W)
   =\inf_{\pi\in S(\mathbb N_0)}
      \sup_{j\geq0}\rho(z_j,w_{\pi(j)}),
 \qquad
 \rho(z,w)=\left|\frac{z-w}{1-\overline w z}\right|.
\]
The infimum removes the arbitrary labeling of the zeros. Our principal
result establishes, on each synthesis-norm bounded family
$\mathcal E\subset\mathcal D_{\mathrm C}(F)$, constants $c,C>0$ such that
\[
 c\,d_{\mathrm{match}}(Z_G,Z_H)
 \leq \|T_G-T_H\|
 \leq C\,d_{\mathrm{match}}(Z_G,Z_H),
 \qquad G,H\in\mathcal E.
\]
In particular, the zero-configuration map is bi-Lipschitz on such
families. The proof requires both directions: control of zeros from
perturbations of synthesis kernels, and control of synthesis operators
from perturbations of normalized Hardy-space evaluations.

We also study limits of Carleson duals in the synthesis-operator
norm. An intrinsic operator-orbit criterion yields norm-closedness,
while uniform interpolation estimates prevent the interpolating
geometry from degenerating on norm-bounded families. Motivated
by the orthogonality condition characterizing Carleson duals,
we introduce nearly Carleson duals through a quantitative
orthogonality defect. We establish stability properties of this
defect and show that the resulting class is strictly larger than
that of Carleson duals, even for Parseval frames. Together with
the metric comparison, our results yield completeness properties
for admissible zero configurations and sufficient conditions
for total disconnectedness of the space of Carleson duals.
Finally, we consider the larger class of interpolating duals,
in which the interpolating Blaschke structure is retained without
the orthogonality constraint, and prove that Carleson duals
form a nowhere dense subset of this class.

The present investigation is further motivated by recent
developments concerning Carleson frames and their applications.
These include phase retrieval for Carleson frames
\cite{HasankhaniFard2026}, Carleson frame methods for
pantograph-type delay differential equations
\cite{MohammadSweidanTrounev2026}, and dynamical representations
of frames in tensor products of Hardy spaces
\cite{SahuRajput2026}. These developments illustrate the
relevance of operator-generated frames in both theoretical
and applied settings.

From a broader perspective, the interplay between analytic
function spaces, operator representations, and geometric
structures also appears in the study of Toeplitz operators
on Arveson and Dirichlet spaces
\cite{AlpayKaptanoglu2007}, as well as in contemporary
harmonic analysis involving operators along curves
\cite{GaitanLie2025}. In this context, the metric and
topological study of Carleson duals provides a framework
for understanding the stability and rigidity of structured
reconstruction systems.

The paper is organized as follows. Section 2 develops
the Hardy-space and dual-frame framework required
throughout the paper. Section 3 establishes
norm-closedness and uniform interpolation estimates.
Section 4 introduces nearly Carleson dual frames
and investigates the quantitative and geometric
properties of their orthogonality defect.
Section 5 develops pseudohyperbolic perturbation
estimates and establishes the bi-Lipschitz metric
correspondence. Finally, Section 6 investigates
the topological rigidity of Carleson duals,
characterizes interpolating dual frames, and
establishes the nowhere density of Carleson duals
within this larger class.

\section{Preliminaries and analytical framework}

Throughout, $\mathcal H$ is a separable infinite-dimensional complex
Hilbert space with inner product linear in the first variable. We identify
$\ell^2(\mathbb N_0)$ with $H^2(\mathbb D)$ by
$(c_k)_{k\geq0}\mapsto\sum_{k\geq0}c_kz^k$, and write $S$ for multiplication
by $z$ on $H^2(\mathbb D)$.

\subsection{Duals and their synthesis kernels}

Let $F=\{f_k\}_{k\geq0}$ be a frame for $\mathcal H$, with bounds
$A_F,B_F>0$. Its analysis operator is
$U_Fx=(\langle x,f_k\rangle)_{k\geq0}$; its synthesis operator is
$T_F=U_F^*$. We identify a dual frame $G$ of $F$ with its synthesis
operator $T_G$, so that
\[
\mathcal D(F)
 =\{T\in\mathcal B(H^2(\mathbb D),\mathcal H):
                         TU_F=I_{\mathcal H}\}.
\]
For $T\in\mathcal D(F)$, the operator $U_FT$ is the bounded projection
onto $\operatorname{ran}U_F$ along $\ker T$. In particular,
\[
H^2(\mathbb D)=\operatorname{ran}U_F\oplus\ker T.
\]
Conversely, a closed complement of $\operatorname{ran}U_F$ determines
exactly one operator in $\mathcal D(F)$. Thus, for a fixed $F$, a dual
synthesis operator is determined by its kernel. We use the metric
$d_{\mathrm s}(G,H)=\|T_G-T_H\|$ on families of dual frames.

\subsection{Interpolation and Carleson duals}

For $w\in\mathbb D$, put
$k_w(z)=(1-\overline wz)^{-1}$ and
$\widehat k_w=\sqrt{1-|w|^2}\,k_w$. Thus
$h(w)=\langle h,k_w\rangle$ for $h\in H^2(\mathbb D)$.
The pseudohyperbolic distance and the separation constant of a
sequence $Z=\{z_j\}_{j\geq0}$ of distinct points are
\[
\rho(z,w)=\left|\frac{z-w}{1-\overline wz}\right|,
\qquad
\delta(Z)=\inf_{j\geq0}\prod_{i\ne j}\rho(z_i,z_j).
\]
We call $Z$ a \emph{Carleson interpolating sequence} if
$\delta(Z)>0$. It then satisfies the Blaschke condition. We write
$B_Z$ for its Blaschke product and
\[
E_Zh=\big(\sqrt{1-|z_j|^2}\,h(z_j)\big)_{j\geq0}
\]
for its normalized evaluation operator. The following classical theorem connects the interpolation
geometry of $Z$ with the operator-theoretic properties
of its normalized evaluation operator.

\begin{theorem}[\cite{Carleson,ShapiroShields,Nikolski}]
\label{thm:carleson-interpolation}
Let $Z=\{z_j\}_{j\geq0}$ be a sequence of distinct
points in $\mathbb D$. Then the following statements
are equivalent:
\begin{enumerate}
\item[(i)] $\delta(Z)>0$.
\item[(ii)] $\{\widehat{k}_{z_j}\}_{j\geq0}$ is a
Riesz sequence in $H^2(\mathbb D)$.
\item[(iii)] The normalized evaluation operator
$E_Z:H^2(\mathbb D)\to\ell^2(\mathbb N_0)$
is bounded and surjective.
\end{enumerate}
Moreover, whenever these conditions hold,
\[
\ker E_Z=B_ZH^2(\mathbb D),
\qquad
\overline{\operatorname{span}}
\{\widehat{k}_{z_j}:j\geq0\}=K_{B_Z}.
\]
\end{theorem}

The classical interpolation
theorem implies that $E_Z:H^2(\mathbb D)\to\ell^2(\mathbb N_0)$ is
bounded and onto, that $\ker E_Z=B_ZH^2(\mathbb D)$, and that
$\{\widehat k_{z_j}\}_{j\geq0}$ is a Riesz basis of
$K_{B_Z}:=H^2(\mathbb D)\ominus B_ZH^2(\mathbb D)$
\cite{Carleson,ShapiroShields,Nikolski}. We shall use the distance
identity
\[
\operatorname{dist}\!\left(
 \widehat k_{z_j},
 \overline{\operatorname{span}}\{\widehat k_{z_i}:i\ne j\}
 \right)
 =\prod_{i\ne j}\rho(z_i,z_j).
\]

A \emph{Carleson frame} is a frame $G=\{D^kg\}_{k\geq0}$ for which
$D e_j=z_je_j$ relative to an orthonormal basis $\{e_j\}_{j\geq0}$,
$Z=\{z_j\}_{j\geq0}$ is Carleson interpolating, and, writing
$g=\sum_{j\geq0}a_je_j$, one has
\[
0<c\leq\frac{|a_j|}{\sqrt{1-|z_j|^2}}\leq C<\infty
\qquad(j\geq0).
\]
If $G$ is also a dual of $F$, we call it a \emph{Carleson dual} of $F$
and write $G\in\mathcal D_{\mathrm C}(F)$. Its synthesis operator
factors as
\[
T_G=V_GE_Z,\qquad
V_G\delta_j=\frac{a_j}{\sqrt{1-|z_j|^2}}e_j.
\]
Here $V_G:\ell^2(\mathbb N_0)\to\mathcal H$ is boundedly invertible
with mutually orthogonal columns. In particular,
$\ker T_G=B_ZH^2(\mathbb D)$. For later reference, define the evaluation vectors
\[
u_F(z)=U_F^*k_z,\qquad
v_F(z)=U_F^*\widehat k_z
=\sqrt{1-|z|^2}\,u_F(z).
\]
In particular, for every $x\in\mathcal H$,
$(U_Fx)(z)=\langle x,u_F(z)\rangle$. The following characterization is used
throughout this paper: a Carleson interpolating sequence
$Z=\{z_j\}_{j\geq0}$ is associated with a Carleson dual of $F$ if and
only if $E_ZU_F$ is boundedly invertible and
$\{v_F(z_j)\}_{j\geq0}$ is orthogonal. In that case the dual is unique
and
\[
T_{G_Z}=(E_ZU_F)^{-1}E_Z.
\]
This is the evaluation-vector characterization established in
\cite{MondalMohapatraStructure}; we do not repeat its proof here.
An interpolating sequence satisfying these conditions is called
\emph{admissible for $F$}. We denote the set of admissible sequences,
regarded as unordered zero configurations, by $\mathscr Z_F$.
Consequently, $G\mapsto Z_G$ defines a bijection from
$\mathcal D_{\mathrm C}(F)$ onto $\mathscr Z_F$.

\subsection{A coefficient-space obstruction}

The orbit of a Carleson frame has $\|D^kg\|\to0$. Beyond the familiar
excess restriction, this decay imposes a compactness condition on
the analysis coefficients of any frame admitting a Carleson dual.
Set
\[
\mathcal X_F
 =\{x\in\mathcal H:U_Fx\in\ell^1(\mathbb N_0)\},
\qquad
\|x\|_{\mathcal X_F}=\|U_Fx\|_{\ell^1}.
\]
Since $U_F$ is bounded below, its range is closed in
$\ell^2(\mathbb N_0)$. Consequently,
$\operatorname{ran}U_F\cap\ell^1(\mathbb N_0)$ is closed
in $\ell^1(\mathbb N_0)$. Thus $\mathcal X_F$ is a Banach
space, and its natural inclusion
$J_F:\mathcal X_F\to\mathcal H$ is bounded, since
$\|x\|\leq A_F^{-1/2}\|U_Fx\|_{\ell^1}$.

\begin{proposition}\label{prop:coefficient-compactness}
If $F$ admits a Carleson dual, then
$J_F:\mathcal X_F\to\mathcal H$ is compact.
Consequently, if there are unit vectors
$x_n\in\mathcal X_F$ such that
$\sup_n\|U_Fx_n\|_{\ell^1}<\infty$ and
$x_n\rightharpoonup0$ in $\mathcal H$,
then $F$ admits no Carleson dual.
\end{proposition}

\begin{proof}
Let $G=\{g_k\}_{k\geq0}$ be a Carleson dual.
Since $\|g_k\|\to0$, the operator
$R_G:\ell^1(\mathbb N_0)\to\mathcal H$ defined by
$R_Gc=\sum_{k\geq0}c_kg_k$ is compact. Indeed,
its finite-rank truncations
$R_{G,N}c=\sum_{k=0}^{N}c_kg_k$ satisfy
\[
\|R_G-R_{G,N}\|
\leq\sup_{k>N}\|g_k\|\longrightarrow0.
\]
By duality,
$J_F=R_G(U_F|_{\mathcal X_F})$.
Since $U_F|_{\mathcal X_F}:\mathcal X_F
\to\ell^1(\mathbb N_0)$ is bounded,
$J_F$ is compact. For the second assertion, suppose that such a
sequence $(x_n)$ exists and that $F$ admits a
Carleson dual. Since $(x_n)$ is bounded in
$\mathcal X_F$, compactness of $J_F$ yields
a norm-convergent subsequence in $\mathcal H$.
Its weak limit is zero, contradicting
$\|x_n\|=1$.
\end{proof}

For example, the obstruction applies if an orthonormal sequence
$(x_n)$ has uniformly bounded $\ell^1$ analysis norms. It also applies
if, relative to an orthonormal basis $(e_j)$, the coefficients satisfy
$|\langle e_j,f_k\rangle|\leq a_{k-j}$ for some
$a\in\ell^1(\mathbb Z)$, since then
$\sup_j\|U_Fe_j\|_{\ell^1}\leq\|a\|_{\ell^1}$.

\section{Norm-closedness and uniform interpolation geometry}

For $T\in\mathcal D(F)$, set
$D_T=TSU_F\in\mathcal B(\mathcal H)$, and for
$G\in\mathcal D_{\mathrm C}(F)$, let $Z_G$ denote its
interpolating zero set. We first establish an intrinsic
operator-theoretic characterization of Carleson duals,
from which norm-closedness and uniform interpolation
estimates follow. These estimates will play a central
role in the subsequent metric analysis.

\begin{theorem}\label{thm:closedness-uniform-geometry}
Let $F$ be a frame for $\mathcal H$ with upper frame bound
$B_F$. Then the following hold.

\begin{enumerate}
\item[(a)] A dual synthesis operator $T\in\mathcal D(F)$ belongs
to $\mathcal D_{\mathrm C}(F)$ if and only if $D_T$ is normal
and $TS=D_TT$.

\item[(b)] The set $\mathcal D_{\mathrm C}(F)$ is closed, and
hence complete, in the synthesis-operator norm. In particular,
if $T_{G_n}\to T$ for $G_n\in\mathcal D_{\mathrm C}(F)$, then
$T=T_G$ for a Carleson dual $G$. Its kernel has the form
$\ker T=B_{Z_G}H^2(\mathbb D)$, where $Z_G$ is an infinite
Carleson interpolating sequence of distinct points.

\item[(c)] If $\varnothing\ne\mathcal E
\subseteq\mathcal D_{\mathrm C}(F)$ and
$M:=\sup_{G\in\mathcal E}\|T_G\|<\infty$, then
\[
\inf_{G\in\mathcal E}\delta(Z_G)
 \geq \frac{1}{M\sqrt{B_F}}.
\]
Moreover, for every
$z\in\bigcup_{G\in\mathcal E}Z_G$, one has
\[
\frac1M\leq\|v_F(z)\|\leq\sqrt{B_F}.
\]

\end{enumerate}
\end{theorem}

\begin{proof}
(a) If $T=T_G$ for a Carleson frame
$G=\{D^kg\}_{k\geq0}$, then $T_GS=DT_G$.
As $T_GU_F=I_{\mathcal H}$, it follows that
$D=T_GSU_F=D_T$, which is normal. Conversely, suppose $D_T$ is normal and $TS=D_TT$.
Put $g=T1$. Then
$Tz^k=D_T^kg$ for every $k\geq0$. Because
$TU_F=I_{\mathcal H}$, $T$ is surjective, so
$\{Tz^k\}_{k\geq0}$ is a frame. The
normal-orbit characterization
\cite{AldroubiNormal} shows that it is a
Carleson frame. Its synthesis operator is
$T\in\mathcal D(F)$, proving (a).

(b) Suppose $T_{G_n}\to T$ in operator norm.
The identities $T_{G_n}U_F=I_{\mathcal H}$ imply
$TU_F=I_{\mathcal H}$. Also,
$D_{T_{G_n}}\to D_T$ in norm. By (a), the
operators $D_{T_{G_n}}$ are normal and
$T_{G_n}S=D_{T_{G_n}}T_{G_n}$. Normality and
the intertwining identity pass to the limit.
Applying (a) again gives $T=T_G$ for a
Carleson dual $G$. The stated kernel form
follows from the evaluation factorization
in Section~2. Finally, a closed subset of
$\mathcal B(H^2(\mathbb D),\mathcal H)$ is
complete.

(c) Fix $G\in\mathcal E$ and write
$G=\{D^kg\}_{k\geq0}$, where
$De_j=z_je_j$ and
$g=\sum_{j\geq0}a_je_j$ for an
orthonormal basis $(e_j)$. Since
$T_GU_F=I_{\mathcal H}$,
\[
B_F^{-1/2}\|x\|
 \leq\|T_G^*x\|
 \leq M\|x\|,
 \qquad x\in\mathcal H.
\]
Writing
$\alpha_j=|a_j|/\sqrt{1-|z_j|^2}$, the
identity $T_G^*e_j=\overline{a_j}k_{z_j}$
gives $B_F^{-1/2}\leq\alpha_j\leq M$.
The image under $T_G^*$ of an orthonormal
expansion in the $e_j$, together with these
bounds, yields
\[
\frac{1}{B_FM^2}\sum_j|c_j|^2
 \leq
 \left\|\sum_j c_j\widehat k_{z_j}\right\|^2
 \leq B_FM^2\sum_j|c_j|^2
\]
for every finitely supported $(c_j)$.
Thus the distance of $\widehat k_{z_j}$
from the closed span of the remaining
normalized kernels is at least
$(M\sqrt{B_F})^{-1}$. By the distance
identity in Section~2, this distance is
$\prod_{i\ne j}\rho(z_i,z_j)$, proving
the separation bound. Finally, $E_{Z_G}U_F=V_G^{-1}$, where
$V_G\delta_j=
a_j(1-|z_j|^2)^{-1/2}e_j$.
Since $(E_{Z_G}U_F)^*\delta_j=v_F(z_j)$,
we obtain $\|v_F(z_j)\|=\alpha_j^{-1}$.
The bounds on $\alpha_j$ give the last assertion.
\end{proof}

In particular, if $G_n\in\mathcal D_{\mathrm C}(F)$ and
$T_{G_n}\to T$ in operator norm, then $T=T_G$ for some
$G\in\mathcal D_{\mathrm C}(F)$, with
$\ker T=B_{Z_G}H^2(\mathbb D)$ and
\[
\delta(Z_G)\geq\frac{1}{\sqrt{B_F}\,\|T\|}.
\]
Thus a norm limit of Carleson duals cannot acquire a
singular inner factor or repeated zeros in its synthesis
kernel.

\section{Nearly Carleson dual frames}
\label{sec:nearly-carleson}

The orthogonality of the evaluation vectors is the decisive
condition in the characterization of Carleson duals. We now
relax that condition quantitatively while retaining the
interpolating zero set and the dual reconstruction identity.
This produces a strictly larger class of structured duals,
even when the prescribed frame is Parseval.

Let $Z=\{z_j\}_{j\geq0}$ be a Carleson interpolating
sequence. If $V:\ell^2(\mathbb N_0)\to\mathcal H$ is
boundedly invertible, put
\[
A_V\delta_j=\|V\delta_j\|\delta_j,
\qquad
Q_V=VA_V^{-1},
\qquad
C_V=Q_V^*Q_V.
\]
Thus the columns of $Q_V$ have norm one, and $C_V$
is their Gram operator.

\begin{definition}\label{def:nearly-carleson}
For $0\leq\varepsilon<1$, a frame $G$ is called an
$\varepsilon$-\emph{nearly Carleson frame} if
\[
T_G=VE_Z
\]
for some Carleson interpolating sequence $Z$ and
boundedly invertible $V:\ell^2(\mathbb N_0)\to
\mathcal H$ satisfying
$\|C_V-I\|\leq\varepsilon$.
If $G$ is also a dual of a frame $F$, it is called
an $\varepsilon$-\emph{nearly Carleson dual} of $F$.
\end{definition}

The condition $\|C_V-I\|\leq\varepsilon$ yields
$(1-\varepsilon)I\leq C_V\leq(1+\varepsilon)I$.
Thus the normalized columns of $V$ form a Riesz basis
with bounds $1-\varepsilon$ and $1+\varepsilon$.
The case $\varepsilon=0$ recovers precisely the
class of Carleson frames. For a frame $F$ and an interpolating sequence $Z$
such that $L_Z:=E_ZU_F$ is boundedly invertible,
define
\[
V_Z=L_Z^{-1},
\qquad
Q_Z\delta_j=
 \frac{V_Z\delta_j}{\|V_Z\delta_j\|},
\qquad
\eta_F(Z)=\|Q_Z^*Q_Z-I\|.
\]
The value $\eta_F(Z)$ is unchanged by reordering
$Z$. A nearly Carleson dual associated with $Z$
exists exactly when $\eta_F(Z)<1$, and then it is
uniquely determined by
\[
T_{G_Z}=L_Z^{-1}E_Z.
\]
More precisely, it is an $\varepsilon$-nearly
Carleson dual if and only if
$\eta_F(Z)\leq\varepsilon$; it is a Carleson
dual if and only if $\eta_F(Z)=0$.

\subsection{Strict enlargement beyond Carleson duals}

Our principal result shows that arbitrarily small
positive defect does not collapse the nearly Carleson
class to the Carleson class. The underlying frame can
even be chosen Parseval.

\begin{theorem}\label{thm:strict-nearly-carleson-enlargement}
For every $0<\varepsilon<1$, there exists a
Parseval frame $F$ for a separable
infinite-dimensional Hilbert space such that $F$
admits an $\varepsilon$-nearly Carleson dual but
admits no Carleson dual.
\end{theorem}

\begin{proof}
Choose $q\in(0,1)$ sufficiently small, set
$z_j=1-q^{j+1}$, and let $Z=\{z_j\}_{j\geq0}$.
Since $\sum_j(1-z_j)<\infty$, $Z$ is a Blaschke
sequence; denote its Blaschke product by $B$.

Take $\mathcal H=K_B:=H^2(\mathbb D)\ominus
BH^2(\mathbb D)$ and let
$U_F:\mathcal H\hookrightarrow H^2(\mathbb D)$
be the inclusion. It is the analysis operator
of the Parseval frame
\[
F=\{P_{K_B}z^k\}_{k\geq0}.
\]
For $w\in\mathbb D$, the evaluation vector of
$F$ is $u_F(w)=P_{K_B}k_w$. The model-space
kernel formula gives, for $z,w\in\mathbb D$,
\[
\langle u_F(w),u_F(z)\rangle
 =
 \frac{1-\overline{B(w)}B(z)}
      {1-\overline wz}.
\]
This quantity never vanishes, because
$|B(z)|,|B(w)|<1$. Hence no sequence of
evaluation vectors of $F$ can be orthogonal.
By the Carleson-dual characterization,
$F$ admits no Carleson dual.

It remains to produce a nearly Carleson dual.
At each zero $z_j$ of $B$, the normalized
evaluation vector in $K_B$ equals the
normalized Hardy-space kernel $\widehat k_{z_j}$.
Writing $r_j=q^{j+1}$, we have, for $i\ne j$,
\[
\big|\langle\widehat k_{z_i},
                   \widehat k_{z_j}\rangle\big|
 =
 \frac{\sqrt{(1-z_i^2)(1-z_j^2)}}
      {1-z_iz_j}
 \leq 2q^{|i-j|/2}.
\]
Let $R$ be the Gram operator of these kernels.
The Schur estimate gives
\[
\|R-I\|
 \leq t_q:=
 \frac{4\sqrt q}{1-\sqrt q}.
\]
Choose $q$ with $t_q<1/2$. Then the kernels
form a Riesz sequence. They are complete in
$K_B$: a function in $K_B$ vanishing on $Z$
also belongs to $BH^2(\mathbb D)$ and is
therefore zero. Thus they form a Riesz basis.
In particular, $Z$ is Carleson interpolating
and $L_Z=E_ZU_F$ is boundedly invertible.

Put $V=L_Z^{-1}$ and $T=VE_Z$. Since
$TU_F=I_{\mathcal H}$, $T$ synthesizes a dual
$G$ of $F$. Moreover,
\[
V^*V=(L_ZL_Z^*)^{-1}=R^{-1}.
\]
Let $A\delta_j=\|V\delta_j\|\delta_j$.
The Gram operator of the normalized columns
of $V$ is $C=A^{-1}R^{-1}A^{-1}$. Since $\|R-I\|\leq t_q<1$, we have
\[
\frac{1}{1+t_q}I
\leq R^{-1}\leq
\frac{1}{1-t_q}I.
\]
As $A^2$ is the diagonal part of $R^{-1}$,
the same inequalities hold for $A^2$.
Consequently,
\[
\frac{1-t_q}{1+t_q}I
\leq C\leq
\frac{1+t_q}{1-t_q}I,
\]
and hence
\[
\eta_F(Z)=\|C-I\|
\leq\frac{2t_q}{1-t_q}.
\]
As $q\downarrow0$, the last bound tends to zero.
Choosing $q$ sufficiently small gives
$0<\eta_F(Z)\leq\varepsilon$, where strict positivity
follows from the nonexistence of Carleson duals of $F$.
Thus $G$ is an $\varepsilon$-nearly Carleson dual
of $F$, completing the proof.
\end{proof}

\begin{example}\label{ex:explicit-nearly-carleson}
The construction is quantitative. For instance,
$q=10^{-6}$ gives $t_q<0.00401$ and
$\eta_F(Z)\leq 2t_q/(1-t_q)<0.0081$.
Thus this choice yields a $0.01$-nearly Carleson
dual of a Parseval frame admitting no Carleson dual.
\end{example}

Not every infinitely redundant frame admits a
nearly Carleson dual. For comparison, let
$\mathcal H=\ell^2(\mathbb N_0)$ and set
$f_{2n}=f_{2n+1}=e_n$. This is a tight frame
with infinite excess. Any dual $\{g_k\}$ must
satisfy $e_n=g_{2n}+g_{2n+1}$, so its vectors
cannot converge to zero in norm. By contrast,
every nearly Carleson frame $G$ satisfies
$g_k=VE_Zz^k\to0$ in norm. Hence this tight
frame has no nearly Carleson dual.

\subsection{Quantitative stability of the defect}

The next theorem records two consequences of
the nearly orthogonal factorization. The first
extends uniform Carleson separation to nearly
Carleson duals. The second shows that a
norm-convergent sequence whose defects vanish
has an exact Carleson-dual limit.

\begin{theorem}\label{thm:nearly-carleson-stability}
Let $F$ be a frame for $\mathcal H$ with upper
frame bound $B_F$.

\begin{enumerate}
\item[(a)] If $G$ is a nearly Carleson dual
associated with $Z$ and $\eta=\eta_F(Z)<1$, then
\[
\delta(Z)\geq
 \frac{\sqrt{1-\eta}}
 {\|T_G\|\sqrt{B_F(1+\eta)}}.
\]
Moreover, the generating operator $D_G=T_GSU_F$
satisfies
\[
\operatorname{dist}(D_G,\mathcal N(\mathcal H))
\leq
2\left(\frac{1}{\sqrt{1-\eta}}-1\right),
\]
where $\mathcal N(\mathcal H)$ denotes the set of
bounded normal operators on $\mathcal H$.
\item[(b)] Suppose $G_n$ are nearly Carleson
duals associated with $Z_n$, with
$\eta_F(Z_n)\to0$ and $T_{G_n}\to T$ in
operator norm. Then $T$ synthesizes a
Carleson dual of $F$.
\end{enumerate}
\end{theorem}

\begin{proof}
(a) Factor $T_G=VE_Z$ as $V=QA$, where
$A\delta_j=\|V\delta_j\|\delta_j$ and
$Q=VA^{-1}$. Put $K=E_Z^*$. Then
$K\delta_j=\widehat k_{z_j}$,
$T_G^*=KAQ^*$, and
\[
\|Q\|\leq\sqrt{1+\eta},
\qquad
\|Q^{-1}\|\leq(1-\eta)^{-1/2}.
\]
The identities $T_GU_F=I_{\mathcal H}$
and $\|U_F\|\leq\sqrt{B_F}$ imply
$\|T_G^*x\|\geq B_F^{-1/2}\|x\|$.
It follows that
\[
\|KAc\|\geq
 \frac{\|c\|}{\sqrt{B_F(1+\eta)}},
\qquad
\|KA\|\leq
 \frac{\|T_G\|}{\sqrt{1-\eta}}.
\]
Since $\|K\delta_j\|=1$, the second bound
gives $\|A\|\leq\|T_G\|/\sqrt{1-\eta}$.
Applying the first bound to $A^{-1}c$
therefore yields
\[
\|Kc\|\geq
 \frac{\sqrt{1-\eta}}
 {\|T_G\|\sqrt{B_F(1+\eta)}}\|c\|.
\]
The distance identity for normalized
reproducing kernels now gives the asserted
bound on $\delta(Z)$. To establish the normality estimate, let
$\Lambda_Z\delta_j=z_j\delta_j$. Since
$E_ZS=\Lambda_ZE_Z$ and $T_GU_F=I_{\mathcal H}$,
we have
\[
D_G=T_GSU_F
=V\Lambda_ZV^{-1}
=Q\Lambda_ZQ^{-1},
\]
where the last equality follows from the fact
that $A$ and $\Lambda_Z$ commute. Write $Q=W C^{1/2}$ for the polar decomposition
of $Q$, where $C=Q^*Q$ and $W$ is unitary.
Then $N=W\Lambda_ZW^*$ is normal. Since
$\|\Lambda_Z\|\leq1$ and $\|C-I\|=\eta$,
functional calculus gives
\[
\begin{aligned}
\|D_G-N\|
&=\|C^{1/2}\Lambda_ZC^{-1/2}-\Lambda_Z\|\\
&\leq
\|C^{1/2}-I\|\|C^{-1/2}\|
+\|C^{-1/2}-I\|\\
&\leq 2\left(\frac{1}{\sqrt{1-\eta}}-1\right).
\end{aligned}
\]
Taking the infimum over normal operators
proves the second assertion of (a).

(b) Write $T_n=T_{G_n}$ and put
$D_n=T_nSU_F$. By the factorization above,
$T_nS=D_nT_n$. Part (a) and
$\eta_F(Z_n)\to0$ imply that there exist
normal operators $N_n$ such that
$\|D_n-N_n\|\to0$. Since $T_n\to T$, we have $D_n\to D:=TSU_F$
in norm. Consequently, $N_n\to D$, and hence
$D$ is normal. Passing to the limit in
$T_nU_F=I_{\mathcal H}$ and $T_nS=D_nT_n$
gives $TU_F=I_{\mathcal H}$ and $TS=DT$.
Theorem~\ref{thm:closedness-uniform-geometry}
therefore shows that $T$ synthesizes a
Carleson dual of $F$.
\end{proof}

Consequently, any family of nearly Carleson duals
satisfying $\|T_G\|\leq M$ and
$\eta_F(Z_G)\leq\eta_0<1$ has uniformly separated
zero configurations, with
\[
\inf_G\delta(Z_G)\geq
\frac{\sqrt{1-\eta_0}}
     {M\sqrt{B_F(1+\eta_0)}}>0.
\]

Define the minimal defect of $F$ by
\[
\varepsilon_*(F)=
\inf\{\eta_F(Z): Z\text{ is Carleson
interpolating and }E_ZU_F\text{ is invertible}\},
\]
with the empty-set infimum equal to $+\infty$.
Part~(b) shows that a vanishing-defect sequence
for a frame without Carleson duals cannot have
a norm-convergent sequence of synthesis operators.
Whether a uniform synthesis bound can replace
norm convergence is a different question.

\begin{conjecture}\label{conj:bounded-vanishing-defect}
Let $F$ be a frame for $\mathcal H$. Suppose there
exists a sequence of Carleson interpolating configurations
$(Z_n)$ such that $E_{Z_n}U_F$ is boundedly invertible,
$\eta_F(Z_n)\to0$, and
\[
\sup_n\|(E_{Z_n}U_F)^{-1}E_{Z_n}\|<\infty.
\]
Then $F$ admits a Carleson dual.
\end{conjecture}
The uniform synthesis bound in
Conjecture~\ref{conj:bounded-vanishing-defect},
together with
Theorem~\ref{thm:nearly-carleson-stability}(a),
ensures uniform separation of the associated zero
configurations. However, these conditions do not
imply norm precompactness, as illustrated by the
binary-choice construction in
\cite{MondalMohapatraStructure}. Thus the conjecture
cannot be resolved merely by extracting a
norm-convergent subsequence and applying
Theorem~\ref{thm:nearly-carleson-stability}(b).

Unlike Theorem~\ref{thm:strict-nearly-carleson-enlargement},
where the prescribed frame may depend on $\varepsilon$,
the conjecture concerns vanishing-defect approximation
for a fixed frame. A positive answer would establish
an attainment principle for the zero-defect threshold
under uniform synthesis bounds.

\subsection{Geometry of the defect sublevel sets}

For $M>0$ and $0\leq\varepsilon<1$, define
\[
\mathscr Z_F(M,\varepsilon)
=\left\{
 Z:\begin{array}{l}
 Z\text{ is Carleson interpolating and }
 L_Z=E_ZU_F\text{ is invertible},\\
 \|L_Z^{-1}E_Z\|\leq M,\quad
 \eta_F(Z)\leq\varepsilon
 \end{array}
\right\}.
\]
These are sets of unordered zero configurations,
equipped with the pseudohyperbolic matching metric
$d_{\mathrm{match}}$. In particular,
$\mathscr Z_F(M,0)$ consists of zero sets
associated with Carleson duals of synthesis norm
at most $M$.

The following result uses the quantitative
evaluation-operator perturbation estimate proved
in Section~\ref{sec:pseudohyperbolic-stability}:
on families with a uniform lower bound for
$\delta(Z)$, sufficiently close matched sequences
have normalized evaluation operators satisfying
$\|E_Z-E_W\|\leq C\,d_{\mathrm{match}}(Z,W)$
after a consistent enumeration.

\begin{proposition}\label{thm:defect-sublevel-geometry}
Fix $M>0$ and $0\leq\varepsilon_0<1$. The
defect map $Z\mapsto\eta_F(Z)$ is locally
Lipschitz on $\mathscr Z_F(M,\varepsilon_0)$,
with a uniform local Lipschitz constant depending
only on $F$, $M$, and $\varepsilon_0$.
Moreover, for every
$0\leq\varepsilon\leq\varepsilon_0$,
$\mathscr Z_F(M,\varepsilon)$ is closed in the
matching-metric space of Carleson interpolating
zero configurations.
\end{proposition}

\begin{proof}
By Theorem~\ref{thm:nearly-carleson-stability}(a),
every $Z\in\mathscr Z_F(M,\varepsilon_0)$ satisfies
\[
\delta(Z)\geq
\delta_0:=
\frac{\sqrt{1-\varepsilon_0}}
     {M\sqrt{B_F(1+\varepsilon_0)}}>0.
\]
The estimates established in the proof of
Theorem~\ref{thm:nearly-carleson-stability}
give $\|V_Z\|
\leq M\sqrt{\frac{1+\varepsilon_0}
{1-\varepsilon_0}}.$ Moreover, writing $V_Z=Q_ZA_Z$, we have
\[
\|E_Z\|
\leq M\sqrt{\frac{B_F(1+\varepsilon_0)}
{1-\varepsilon_0}}.
\]
Since $V_Z^{-1}=E_ZU_F$, the operators
$V_Z^{-1}$ are also uniformly bounded.
Consequently, the column norms $\|V_Z\delta_j\|$
are uniformly bounded above and away from zero.
Let $Z,W\in\mathscr Z_F(M,\varepsilon_0)$
be distinct and sufficiently close in
$d_{\mathrm{match}}$. Choose enumerations
such that $\eta(Z,W)\leq2d_{\mathrm{match}}(Z,W)$.
By Theorem~\ref{thm:evaluation-operator-perturbation}
and the uniform bounds established above,
$\|E_Z-E_W\|\leq C_0d_{\mathrm{match}}(Z,W)$.
The inverse identity $V_Z-V_W=V_Z(E_W-E_Z)U_FV_W$
therefore gives
\[
\|V_Z-V_W\|\leq C_1d_{\mathrm{match}}(Z,W).
\]
Writing $A_Z\delta_j=\|V_Z\delta_j\|\delta_j$,
we have
\[
\|A_Z-A_W\|
=\sup_j\big|\|V_Z\delta_j\|-\|V_W\delta_j\|\big|
\leq\|V_Z-V_W\|.
\]Since the column norms are uniformly bounded away
from zero, the inverse identity gives
$\|A_Z^{-1}-A_W^{-1}\|\leq C\|V_Z-V_W\|$.
Using $Q_Z=V_ZA_Z^{-1}$, we obtain $\|Q_Z-Q_W\|
\leq C_2d_{\mathrm{match}}(Z,W).$ Since the $Q_Z$ are uniformly bounded,
\[
|\eta_F(Z)-\eta_F(W)|
 \leq\|Q_Z^*Q_Z-Q_W^*Q_W\|
 \leq C_3d_{\mathrm{match}}(Z,W).
\]
This proves the first assertion.

Now suppose $Z_n\in\mathscr Z_F(M,\varepsilon)$
and $Z_n\to Z$ in the matching metric, where
$Z$ is Carleson interpolating. After consistent
enumeration, the same perturbation estimate gives
$E_{Z_n}\to E_Z$ in norm. The uniform bounds
on $V_{Z_n}=L_{Z_n}^{-1}$ imply that
$L_Z=E_ZU_F$ is invertible and
$V_{Z_n}\to V_Z$ in norm. Consequently,
$T_{G_{Z_n}}\to T_{G_Z}$ and
$\eta_F(Z_n)\to\eta_F(Z)$. Taking limits
in the defining inequalities yields
$\|T_{G_Z}\|\leq M$ and
$\eta_F(Z)\leq\varepsilon$. Thus
$Z\in\mathscr Z_F(M,\varepsilon)$.
\end{proof}

\section{Pseudohyperbolic stability and bi-Lipschitz geometry}
\label{sec:pseudohyperbolic-stability}

Let $F$ be a frame for $\mathcal H$. For
$G\in\mathcal D_{\mathrm C}(F)$, write $Z_G$
for its admissible interpolating zero set.
We compare the synthesis-operator norm on
$\mathcal D_{\mathrm C}(F)$ with the geometry
of these zero sets. For interpolating sequences
$Z=\{z_j\}_{j\geq0}$ and
$W=\{w_j\}_{j\geq0}$, regarded without a
preferred enumeration, define
\[
d_{\mathrm{match}}(Z,W)
 =\inf_{\pi\in\mathfrak S(\mathbb N_0)}
    \sup_{j\geq0}\rho(z_j,w_{\pi(j)}),
\]
where $\rho$ is the pseudohyperbolic metric
and $\mathfrak S(\mathbb N_0)$ is the permutation
group of $\mathbb N_0$. For fixed enumerations,
we also write
$\eta(Z,W)=\sup_j\rho(z_j,w_j)$. Since interpolating sequences have no accumulation
points in $\mathbb D$, the identity
$d_{\mathrm{match}}(Z,W)=0$ implies $Z=W$.
Symmetry and the triangle inequality follow from
the corresponding properties of $\rho$ and the
composition of matchings. Thus $d_{\mathrm{match}}$
defines a metric on unordered interpolating
zero configurations.

The principal result of this section is that,
on each synthesis-norm bounded family of
Carleson duals, the map $G\mapsto Z_G$ is
bi-Lipschitz. The converse direction requires
an operator-norm estimate for simultaneous
perturbations of infinitely many evaluations;
we establish that estimate first.

\subsection{Perturbation of normalized evaluations}

Recall that
$E_Zh=(\sqrt{1-|z_j|^2}\,h(z_j))_{j\geq0}$.
The following estimate applies to interpolating
sequences independently of whether they are
admissible zero sets for a prescribed frame.

\begin{theorem}\label{thm:evaluation-operator-perturbation}
For every $\delta>0$ and $L>0$, there exist
$r=r(\delta)>0$ and $C=C(\delta,L)>0$ with
the following property. Suppose $Z=\{z_j\}_{j\geq0}$
is Carleson interpolating with $\delta(Z)\geq\delta$
and $\|E_Z\|\leq L$. If
$W=\{w_j\}_{j\geq0}\subset\mathbb D$ satisfies
$\eta(Z,W)<r$, then $E_W$ is bounded and
\[
\|E_Z-E_W\|\leq C\eta(Z,W).
\]
Moreover, if $a_Z>0$ satisfies
$\|E_Z^*c\|\geq a_Z\|c\|$ for every
$c\in\ell^2(\mathbb N_0)$ and
$C\eta(Z,W)<a_Z$, then $W$ is also
Carleson interpolating.
\end{theorem}

\begin{proof}
Since $\delta(Z)\geq\delta$, the points of $Z$
are pairwise pseudohyperbolically separated by
at least $\delta$. Choose $r=r(\delta)>0$
sufficiently small that the disks
$\Delta(z_j,2r)$ are pairwise disjoint.
By subharmonicity of $|h'|^2$ and the
comparability of $1-|\zeta|^2$ and
$1-|z_j|^2$ on $\Delta(z_j,2r)$, we obtain
\[
\sup_{\zeta\in\Delta(z_j,r)}|h'(\zeta)|^2
\leq
\frac{C_r}{(1-|z_j|^2)^2}
\int_{\Delta(z_j,2r)}|h'(w)|^2\,dA(w).
\]
Multiplying by $(1-|z_j|^2)^3$ and summing
over $j$, the disjointness of the larger disks
gives
\[
\begin{aligned}
&\sum_{j\geq0}(1-|z_j|^2)^3
\sup_{\zeta\in\Delta(z_j,r)}|h'(\zeta)|^2 \quad \leq \quad
C_r\int_{\mathbb D}|h'(w)|^2
(1-|w|^2)\,dA(w)
\leq C_r\|h\|_{H^2}^2,
\end{aligned}
\]
where the last inequality follows from the
Hardy-space area identity, with $dA$ denoting
normalized area measure. Put $s_j=1-|z_j|^2$ and
$t_j=1-|w_j|^2$. For $\eta(Z,W)<r$,
pseudohyperbolic geometry gives, uniformly
in $j$,
\[
t_j\asymp s_j,\qquad
|z_j-w_j|\leq C_r\eta(Z,W)s_j,\qquad
|\sqrt{s_j}-\sqrt{t_j}|
 \leq C_r\eta(Z,W)\sqrt{s_j}.
\]
Decompose the difference of evaluations as
\[
\sqrt{s_j}h(z_j)-\sqrt{t_j}h(w_j)
 =(\sqrt{s_j}-\sqrt{t_j})h(z_j)
  +\sqrt{t_j}\bigl(h(z_j)-h(w_j)\bigr).
\]
The first term is controlled in $\ell^2$ by
$C_r\|E_Z\|\eta(Z,W)\|h\|_{H^2}$.
The segment from $z_j$ to $w_j$ lies in
$\Delta(z_j,r)$, so the derivative estimate
controls the second term by
$C_\delta\eta(Z,W)\|h\|_{H^2}$.
Taking the supremum over $\|h\|_{H^2}=1$
proves the operator estimate. Finally, for every $c\in\ell^2(\mathbb N_0)$,
\[
\begin{aligned}
\|E_W^*c\|
&\geq\|E_Z^*c\|-\|(E_W^*-E_Z^*)c\| \geq \bigl(a_Z-C\eta(Z,W)\bigr)\|c\|.
\end{aligned}
\]
Hence, if $C\eta(Z,W)<a_Z$, the operator
$E_W^*$ is bounded below. Consequently, the
normalized reproducing kernels associated with
$W$ form a Riesz sequence, and
Theorem~\ref{thm:carleson-interpolation}
implies that $W$ is Carleson interpolating.
\end{proof}

\subsection{The metric comparison}

For a bounded family of Carleson duals, the
uniform-separation theorem supplies the
constants needed in both directions of the
comparison. The estimate below is global on
that family; no assumption that the two duals
are initially close is needed.

\begin{theorem}\label{thm:global-bilipschitz}
Let $F$ have upper frame bound $B_F$, and let
$\varnothing\ne\mathcal E\subseteq
\mathcal D_{\mathrm C}(F)$ satisfy
$M:=\sup_{G\in\mathcal E}\|T_G\|<\infty$.
There exist $c_{F,M},C_{F,M}>0$ such that
\[
c_{F,M}\,d_{\mathrm{match}}(Z_G,Z_H)
 \leq\|T_G-T_H\|
 \leq C_{F,M}\,d_{\mathrm{match}}(Z_G,Z_H)
\]
for all $G,H\in\mathcal E$. Thus the
zero-configuration map is a bi-Lipschitz
homeomorphism from $\mathcal E$ onto its image.
\end{theorem}

\begin{proof}
Put $\delta_0=(M\sqrt{B_F})^{-1}$. By
Theorem~\ref{thm:closedness-uniform-geometry},
$\delta(Z_G)\geq\delta_0$ for every $G\in\mathcal E$.

We first control zero sets by synthesis operators.
Let $Z=Z_G$, $W=Z_H$, and denote by $P_Z,P_W$
the orthogonal projections onto $B_ZH^2(\mathbb D)$
and $B_WH^2(\mathbb D)$, respectively. The identities
$T_GU_F=T_HU_F=I_{\mathcal H}$ imply
\[
\|P_Z-P_W\|
\leq\sqrt{B_F}\,\|T_G-T_H\|.
\]
Indeed, for $h\in\ker T_G$, the vector
$h-U_FT_Hh$ belongs to $\ker T_H$, and hence
\[
\operatorname{dist}(h,\ker T_H)
\leq\|U_FT_Hh\|
\leq\sqrt{B_F}\,\|T_H-T_G\|\|h\|.
\]
Interchanging $G$ and $H$ and using the standard
gap formula for orthogonal projections gives
the asserted inequality. For $z\in Z$, the normalized reproducing kernel
$\widehat k_z$ belongs to $K_{B_Z}$, so
$P_Z\widehat k_z=0$. Moreover, the identity
$P_W=M_{B_W}M_{B_W}^*$, where $M_{B_W}$ denotes
multiplication by $B_W$, gives
$\|P_W\widehat k_z\|=|B_W(z)|$. Consequently,
\[
|B_W(z)|
=\|(P_W-P_Z)\widehat k_z\|
\leq\sqrt{B_F}\,\|T_G-T_H\|,
\qquad z\in Z.
\]
Interchanging $Z$ and $W$ yields
\[
|B_Z(w)|
\leq\sqrt{B_F}\,\|T_G-T_H\|,
\qquad w\in W.
\]

Set $r=\delta_0/4$. For $w\in W$, write
$B_W=b_wB_{W\setminus\{w\}}$, where $b_w$
is the elementary Blaschke factor associated with
$w$. Since $|B_{W\setminus\{w\}}(w)|\geq\delta_0$,
the Schwarz--Pick lemma gives
\[
|B_{W\setminus\{w\}}(\zeta)|
\geq\frac{\delta_0-r}{1-\delta_0r}
\geq\frac{\delta_0}{2}
\]
whenever $\rho(\zeta,w)\leq r$. Hence
\[
|B_W(\zeta)|
\geq\frac{\delta_0}{2}\rho(\zeta,w),
\qquad \zeta\in\overline{\Delta(w,r)}.
\]
Since the points of $W$ are pairwise
pseudohyperbolically separated by at least $\delta_0$,
the disks $\Delta(w,r)$ are pairwise disjoint.
Every finite partial sequence of $W$ retains
a separation constant of at least $\delta_0$.
Thus the same lower bound holds for the corresponding
finite Blaschke products on the boundaries of their
respective disks. Since each finite Blaschke product
has modulus one on $\partial\mathbb D$, the
minimum-modulus principle gives the lower bound
$r\delta_0/2$ outside these disks. Passing to the
locally uniform limit yields
\[
|B_W(\zeta)|\geq\frac{r\delta_0}{2},
\qquad
\zeta\notin\bigcup_{w\in W}\Delta(w,r).
\]
The same estimates hold for $B_Z$.

Put $d=\|T_G-T_H\|$. If
$d<\delta_0^2/(8\sqrt{B_F})$, the preceding
estimates imply that every point of $Z$ belongs
to a unique disk $\Delta(w,r)$, $w\in W$,
and conversely. Since $\rho$ is symmetric and
the disks within each family are pairwise disjoint,
the resulting assignments are inverse bijections.
Moreover, for every matched pair $(z,w)$,
\[
\rho(z,w)
\leq\frac{2}{\delta_0}|B_W(z)|
\leq\frac{2\sqrt{B_F}}{\delta_0}d.
\]
Consequently, $d_{\mathrm{match}}(Z,W)
\leq\frac{2\sqrt{B_F}}{\delta_0}d.$
If $d\geq\delta_0^2/(8\sqrt{B_F})$, then
$d_{\mathrm{match}}(Z,W)\leq1$ gives $d_{\mathrm{match}}(Z,W)
\leq\frac{8\sqrt{B_F}}{\delta_0^2}d.$
Combining the two cases and recalling that
$\delta_0=(M\sqrt{B_F})^{-1}\leq1$, we obtain
\[
d_{\mathrm{match}}(Z,W)
\leq8M^2B_F^{3/2}\|T_G-T_H\|.
\]
This proves the first inequality globally.

For the reverse inequality, choose enumerations
of $Z$ and $W$ for which $\eta(Z,W)$ approaches
$d_{\mathrm{match}}(Z,W)$. Write
$V_Z=(E_ZU_F)^{-1}$ and $V_W=(E_WU_F)^{-1}$.
Since $H$ is a Carleson dual, the columns of
$V_W$ are mutually orthogonal and
\[
\|V_W\|
=\sup_j\|V_W\delta_j\|
\leq\|T_H\|\leq M,
\]
where the first inequality follows from
$T_H^*\!=E_W^*V_W^*$ and
$\|E_W^*\delta_j\|=1$.
Also, $\|I-U_FT_G\|\leq1+M\sqrt{B_F}$ and
$E_Z(I-U_FT_G)=0$. Using $T_HU_F=I_{\mathcal H}$,
we obtain
\[
\begin{aligned}
T_H-T_G
&=T_H(I-U_FT_G) = V_WE_W(I-U_FT_G)=V_W(E_W-E_Z)(I-U_FT_G).
\end{aligned}
\]

By the Riesz bounds established in the proof of
Theorem~\ref{thm:closedness-uniform-geometry},
we have $\delta(Z_G)\geq\delta_0$ and
$\|E_{Z_G}\|\leq M\sqrt{B_F}$ for every
$G\in\mathcal E$. Hence
Theorem~\ref{thm:evaluation-operator-perturbation}
provides uniform constants $r_0,C_0>0$,
depending only on $F$ and $M$, such that
\[
\|E_Z-E_W\|\leq C_0\eta(Z,W)
\]
whenever $\eta(Z,W)<r_0$. Therefore,
\[
\|T_H-T_G\|
\leq MC_0(1+M\sqrt{B_F})\eta(Z,W).
\]
Taking the infimum over all such matchings gives
\[
\|T_H-T_G\|
\leq MC_0(1+M\sqrt{B_F})
d_{\mathrm{match}}(Z,W)
\]
whenever $d_{\mathrm{match}}(Z,W)<r_0$.
For $d_{\mathrm{match}}(Z,W)\geq r_0$, we have
\[
\|T_H-T_G\|\leq2M
\leq\frac{2M}{r_0}d_{\mathrm{match}}(Z,W).
\]
Consequently, the asserted inequalities hold with
\[
c_{F,M}=\frac{1}{8M^2B_F^{3/2}},
\qquad
C_{F,M}=
\max\left\{
MC_0(1+M\sqrt{B_F}),\frac{2M}{r_0}
\right\}.
\]
The bi-Lipschitz homeomorphism assertion follows
from the bijective correspondence between Carleson
duals and their admissible zero configurations.
\end{proof}

For $M>0$, set
\[
\mathcal D_{\mathrm C}^{M}(F)
 =\{G\in\mathcal D_{\mathrm C}(F):
                         \|T_G\|\leq M\},
\qquad
\mathscr Z_F^{M}
 =\{Z_G:G\in\mathcal D_{\mathrm C}^{M}(F)\}.
\]

\begin{corollary}\label{cor:complete-zero-configurations}
The metric space
$(\mathscr Z_F^{M},d_{\mathrm{match}})$
is complete.
\end{corollary}

\begin{proof}
By Theorem~\ref{thm:global-bilipschitz},
a matching-metric Cauchy sequence in
$\mathscr Z_F^M$ corresponds to a
synthesis-norm Cauchy sequence in
$\mathcal D_{\mathrm C}^M(F)$. The latter
set is complete by norm-closedness of
$\mathcal D_{\mathrm C}(F)$ and the
condition $\|T_G\|\leq M$. Applying the
bi-Lipschitz estimate once more identifies
the limit zero configuration.
\end{proof}

\section{Topological rigidity and interpolating dual frames}
\label{sec:topological-rigidity}

The bi-Lipschitz correspondence established in
Theorem~\ref{thm:global-bilipschitz} provides a
framework for investigating the topological
structure of Carleson dual frames. In this section,
we examine rigidity from two complementary
perspectives. We first establish sufficient
conditions for the triviality of connected
components of $\mathcal D_{\mathrm C}(F)$.
We then introduce the larger class of interpolating
dual frames, characterized through operators
similar to diagonal operators, and show that
Carleson duals form a nowhere dense subset of
this class.

\subsection{Connected components of Carleson duals}

The bi-Lipschitz correspondence of
Theorem~\ref{thm:global-bilipschitz} transfers
local information between Carleson duals and
their interpolating zero sets. Connectedness,
however, depends on which zeros can occur as
the dual varies. Put
\[
\Lambda_F
 =\bigcup_{G\in\mathcal D_{\mathrm C}(F)}Z_G
 \subseteq\mathbb D.
\]
The following theorem gives two sufficient
conditions for rigidity. The first concerns
the topology of all admissible zeros; the
second requires only one isolated admissible
zero in each zero configuration.

\begin{theorem}\label{thm:topological-rigidity}
Let $F$ be a frame for $\mathcal H$. Then the
following assertions hold:
\begin{enumerate}
\item[(a)] If $\Lambda_F$ is zero-dimensional
in its relative topology, then
$\mathcal D_{\mathrm C}(F)$ is totally disconnected
in the synthesis-operator norm topology.
\item[(b)] If $G\in\mathcal D_{\mathrm C}(F)$
and $Z_G$ contains a point isolated in $\Lambda_F$,
then the connected component of $G$ in
$\mathcal D_{\mathrm C}(F)$ is the singleton $\{G\}$.
\end{enumerate}
In particular, $\mathcal D_{\mathrm C}(F)$ is
totally disconnected whenever every admissible
zero configuration contains a point isolated in
$\Lambda_F$.
\end{theorem}

\begin{proof}
By Theorem~\ref{thm:global-bilipschitz}, convergence
in the synthesis-operator norm implies convergence
of the corresponding zero configurations in the
matching metric. Indeed, the theorem applies on
every norm-bounded neighborhood of a fixed dual.

First assume (a), and let $\mathcal C$ be a nonempty
connected subset of $\mathcal D_{\mathrm C}(F)$.
Suppose that $G_0,G_1\in\mathcal C$ are distinct.
By uniqueness of the dual associated with a
prescribed zero configuration, $Z_{G_0}\ne Z_{G_1}$.
After interchanging the two duals if necessary,
choose $z_0\in Z_{G_0}\setminus Z_{G_1}$.

Choose a disk $V$ with compact closure in
$\mathbb D$ such that
$\overline V\cap Z_{G_0}=\{z_0\}$ and
$\overline V\cap Z_{G_1}=\varnothing$.
By zero-dimensionality, there exists a relatively
clopen subset $W$ of $\Lambda_F$ satisfying
$z_0\in W\subseteq V\cap\Lambda_F$.

For $G\in\mathcal C$, define
$\nu_W(G)=\#(Z_G\cap W)$. This number is finite
because $W$ is contained in a compact subset of
$\mathbb D$. Moreover, $\nu_W$ is locally constant.
Indeed, fix $G\in\mathcal C$ and choose a compact
disk containing $\overline V$ in its interior
whose boundary avoids $Z_G$. By
Theorem~\ref{thm:global-bilipschitz}, sufficiently
close duals admit matchings with $Z_G$ having
arbitrarily small pseudohyperbolic displacement.
Consequently, the finitely many zeros in this
disk remain inside it, and no other zeros enter it.
Since both $W$ and $\Lambda_F\setminus W$ are
relatively open, the matched zeros retain their
membership in $W$. Thus $\nu_W$ is locally constant.

Connectedness implies that $\nu_W$ is constant
on $\mathcal C$, contradicting
$\nu_W(G_0)=1$ and $\nu_W(G_1)=0$.
Hence $\mathcal C$ is a singleton, proving (a).

For (b), let $\mathcal C$ be the connected component
of $G_0\in\mathcal D_{\mathrm C}(F)$ and suppose
that $z_0\in Z_{G_0}$ is isolated in $\Lambda_F$.
Consider
\[
\mathcal C_{z_0}
=\{G\in\mathcal C:z_0\in Z_G\}.
\]
By local matching stability and the isolation of
$z_0$ in $\Lambda_F$, the set $\mathcal C_{z_0}$
is open in $\mathcal C$. It is also closed:
if $G_n\to G$ in synthesis norm and
$z_0\in Z_{G_n}$ for every $n$, matching convergence
implies that $z_0$ belongs to the relatively closed
set $Z_G$. Since $G_0\in\mathcal C_{z_0}$,
connectedness yields $\mathcal C_{z_0}=\mathcal C$.

Define the analytic function
\[
h_{z_0}(z)=\bigl(U_Fu_F(z_0)\bigr)(z).
\]
Since $h_{z_0}(z_0)=\|u_F(z_0)\|^2>0$,
this function is not identically zero.
For every $G\in\mathcal C$ and
$z\in Z_G\setminus\{z_0\}$, orthogonality of
the associated evaluation vectors gives
$h_{z_0}(z)=0$. Therefore,
\[
\bigcup_{G\in\mathcal C}Z_G
\subseteq
\{z_0\}\cup\{z\in\mathbb D:h_{z_0}(z)=0\}.
\]
The set on the right is relatively closed and
discrete in $\mathbb D$, and hence zero-dimensional.
Applying the argument of part (a) to $\mathcal C$
and its union of zero configurations shows that
$\mathcal C=\{G_0\}$.
\end{proof}

In particular, $\mathcal D_{\mathrm C}(F)$ is
totally disconnected whenever $\Lambda_F$ is
countable, since every countable metric space
is zero-dimensional.

\subsection{Characterization of interpolating duals}

We now consider the larger class of dual frames
whose synthesis kernels are generated by
interpolating Blaschke products, without imposing
orthogonality of the associated evaluation vectors.
This class admits a natural characterization
through operators similar to diagonal operators.
Its perturbation geometry reveals that Carleson
duality is a rigid additional condition.

A dual frame $G$ of $F$ is called an
\emph{interpolating dual} if
$\ker T_G=B_ZH^2(\mathbb D)$ for some Carleson
interpolating sequence $Z$. We denote the collection
of all interpolating duals by $\mathcal D_{\mathrm I}(F)$.
Clearly,
\[
\mathcal D_{\mathrm C}(F)
\subseteq\mathcal D_{\mathrm I}(F)
\subseteq\mathcal D(F).
\]
Recall that $\ker E_Z=B_ZH^2(\mathbb D)$ and
$E_ZS=\Lambda_ZE_Z$, where
$\Lambda_Z\delta_j=z_j\delta_j$.

\begin{theorem}\label{thm:interpolating-dual-characterization}
For a dual frame \(G\) of \(F\), the following are equivalent:
\begin{enumerate}
\item[(i)] \(G\in\mathcal D_{\mathrm I}(F)\).
\item[(ii)] There is a Carleson interpolating sequence \(Z\)
such that \(E_ZU_F\) is boundedly invertible and
\[
T_G=(E_ZU_F)^{-1}E_Z.
\]
\item[(iii)] There are a boundedly invertible operator
\(V:\ell^2(\mathbb N_0)\to\mathcal H\), a diagonal operator
\(\Lambda_Z\) whose entries form a Carleson interpolating
sequence \(Z\), and a vector \(g\in\mathcal H\) such that
\[
G=\{D^kg\}_{k\geq0},
\qquad D=V\Lambda_ZV^{-1}.
\]
\end{enumerate}
For a prescribed sequence \(Z\) in (ii), the corresponding
interpolating dual is unique.
\end{theorem}

\begin{proof}
Suppose (i) holds and \(\ker T_G=B_ZH^2(\mathbb D)\).
The duality identity \(T_GU_F=I_{\mathcal H}\) gives
\[
H^2(\mathbb D)=\operatorname{ran}U_F\oplus\ker T_G.
\]
Because \(\ker E_Z=\ker T_G\), the restriction of \(E_Z\) to
\(\operatorname{ran}U_F\) is bijective. Hence \(E_ZU_F\) is
boundedly invertible. Also,
\(h-U_FT_Gh\in\ker E_Z\) for every \(h\in H^2(\mathbb D)\);
applying \(E_Z\) proves (ii).

Assume (ii), put \(V=(E_ZU_F)^{-1}\), and set
\(D=V\Lambda_ZV^{-1}\). The identity \(E_ZS=\Lambda_ZE_Z\)
implies \(T_GS=DT_G\). Taking \(g=T_G1\) gives
\(g_k=T_Gz^k=D^kg\), proving (iii).

Finally, suppose (iii) holds. Writing
$V^{-1}g=(a_j)_{j\geq0}$, we have
$V^{-1}g_k=(a_jz_j^k)_{j\geq0}$.
Since $G$ is a frame and $V$ is invertible,
the operator $T_0=V^{-1}T_G$ is bounded and
surjective. Moreover, $T_0^*\delta_j=\overline{a_j}k_{z_j},
\quad j\geq0.$
As $T_0^*$ is bounded and bounded below,
there exist constants $c,C>0$ such that
\[
c\leq\frac{|a_j|}{\sqrt{1-|z_j|^2}}
\leq C,\qquad j\geq0.
\]
Define the boundedly invertible diagonal operator
$A$ on $\ell^2(\mathbb N_0)$ by $A\delta_j=
\frac{a_j}{\sqrt{1-|z_j|^2}}\delta_j.$
Then $T_0=AE_Z$, and consequently,
\[
\ker T_G=\ker T_0=\ker E_Z
=B_ZH^2(\mathbb D).
\]
Thus (i) holds. Uniqueness in (ii) follows
directly from the formula for $T_G$.
\end{proof}

\subsection{Perturbation stability and nowhere density}

For two indexed sequences \(Z=(z_j)\) and \(W=(w_j)\), recall
\[
\eta(Z,W)=\sup_{j\geq0}\rho(z_j,w_j),
\]
where \(\rho\) is the pseudohyperbolic metric. We use the
evaluation-operator perturbation estimate established earlier:
for each Carleson interpolating sequence \(Z\), sufficiently
small \(\eta(Z,W)\) ensures that \(W\) is interpolating and
\(\|E_W-E_Z\|\leq C_Z\eta(Z,W)\).

\begin{proposition}\label{prop:interpolating-dual-perturbation}
Let \(G_Z\in\mathcal D_{\mathrm I}(F)\) have synthesis kernel
\(B_ZH^2(\mathbb D)\). There are constants \(r,C>0\) such that
whenever \(\eta(Z,W)<r\), the operator \(E_WU_F\) is boundedly
invertible and
\[
T_W=(E_WU_F)^{-1}E_W
\]
is the synthesis operator of an interpolating dual of \(F\).
Moreover,
\[
\ker T_W=B_WH^2(\mathbb D),
\qquad
\|T_W-T_{G_Z}\|\leq C\eta(Z,W).
\]
\end{proposition}

\begin{proof}
Put $A_Z=E_ZU_F$ and $A_W=E_WU_F$.
By Theorem~\ref{thm:interpolating-dual-characterization},
$A_Z$ is boundedly invertible.
Theorem~\ref{thm:evaluation-operator-perturbation}
ensures that, for sufficiently small $\eta(Z,W)$,
the sequence $W$ is Carleson interpolating and
$\|E_W-E_Z\|\leq C_Z\eta(Z,W)$.
Consequently,
\[
\|A_Z^{-1}(A_W-A_Z)\|
\leq\|A_Z^{-1}\|\|U_F\|C_Z\eta(Z,W).
\]
Choosing $r>0$ sufficiently small makes the
right-hand side less than $1/2$ whenever
$\eta(Z,W)<r$. The Neumann series argument
then shows that $A_W$ is invertible and
$\|A_W^{-1}\|\leq2\|A_Z^{-1}\|$. Since $T_WU_F=I_{\mathcal H}$, the operator
$T_W$ synthesizes a dual frame of $F$.
Moreover, invertibility of $A_W$ gives
$\ker T_W=\ker E_W=B_WH^2(\mathbb D)$.
Finally,
\[
T_W-T_{G_Z}
=A_W^{-1}(E_W-E_Z)(I-U_FT_{G_Z}),
\]
and hence
\[
\begin{aligned}
\|T_W-T_{G_Z}\|
&\leq 2\|A_Z^{-1}\|C_Z
\bigl(1+\|U_F\|\|T_{G_Z}\|\bigr)\eta(Z,W).
\end{aligned}
\]
This proves the asserted estimate.
\end{proof}

The proposition permits a perturbation of a single zero while
keeping all other zeros fixed. The orthogonality required of a
Carleson dual generally cannot survive this perturbation.

\begin{theorem}\label{thm:nowhere-dense-carleson}
The set $\mathcal D_{\mathrm C}(F)$ is nowhere
dense in $\mathcal D_{\mathrm I}(F)$ in the
synthesis-operator norm topology. More precisely,
for every $G\in\mathcal D_{\mathrm C}(F)$ and
every $z_0\in Z_G$, all sufficiently small
nontrivial perturbations of $z_0$, with the
remaining zeros fixed, generate interpolating
duals that are not Carleson duals.
\end{theorem}

\begin{proof}
By Theorem~\ref{thm:closedness-uniform-geometry},
$\mathcal D_{\mathrm C}(F)$ is relatively closed
in $\mathcal D_{\mathrm I}(F)$. It therefore
suffices to show that it has empty relative interior.

Fix $G\in\mathcal D_{\mathrm C}(F)$ with associated
zero configuration $Z$, and choose $z_0\in Z$.
Take $z_1\in Z\setminus\{z_0\}$ and define
\[
h(z)=\bigl(U_Fu_F(z_1)\bigr)(z),
\qquad z\in\mathbb D.
\]
Orthogonality of the associated evaluation vectors
gives $h(z_0)=0$, whereas
$h(z_1)=\|u_F(z_1)\|^2>0$.
Thus $h$ is a nonzero analytic function.
Since its zeros are isolated and $Z$ is discrete
in $\mathbb D$, there exists a neighborhood $V$
of $z_0$ such that
\[
V\cap Z=\{z_0\},
\qquad
h(w)\ne0 \quad(w\in V\setminus\{z_0\}).
\]

For $w\in V$, put
$Z(w)=(Z\setminus\{z_0\})\cup\{w\}$,
with the natural indexing inherited from $Z$.
By Proposition~\ref{prop:interpolating-dual-perturbation},
after shrinking $V$ if necessary, $Z(w)$ generates
an interpolating dual $G_w$ satisfying
\[
\|T_{G_w}-T_G\|\leq C\rho(w,z_0).
\]
However, for every $w\in V\setminus\{z_0\}$,
\[
\langle u_F(z_1),u_F(w)\rangle=h(w)\ne0.
\]
Hence the evaluation vectors associated with
$Z(w)$ are not mutually orthogonal.
Since $\ker T_{G_w}=B_{Z(w)}H^2(\mathbb D)$,
uniqueness of the zero set of its inner generator
rules out any other interpolating zero configuration
representing $G_w$. Consequently,
$G_w\notin\mathcal D_{\mathrm C}(F)$ whenever
$w\ne z_0$.

As $T_{G_w}\to T_G$ when $w\to z_0$, every
relative neighborhood of $G$ in
$\mathcal D_{\mathrm I}(F)$ contains an interpolating
dual that is not a Carleson dual. Thus
$\mathcal D_{\mathrm C}(F)$ has empty relative
interior and is therefore nowhere dense.
\end{proof}

\section*{Concluding remarks}

The results of this paper connect the operator-norm
geometry of Carleson dual frames with the
pseudohyperbolic geometry of their admissible
zero configurations. The introduction of nearly
Carleson duals provides a quantitative relaxation
of the orthogonality constraint, while the
nowhere-density theorem demonstrates its rigidity
within the larger class of interpolating duals.
An important remaining question is whether
uniformly bounded vanishing-defect approximations
necessarily yield an exact Carleson dual, as
formulated in Conjecture~\ref{conj:bounded-vanishing-defect}.

\section{Acknowledgment}
\noindent
The first author is grateful to the Mohapatra Family Foundation and the
College of Graduate Studies at the University of Central Florida for
supporting his postdoctoral fellowship during the course of this research.

\section{Declaration} 
\noindent Ethical approval: Not applicable.\\
Data Availability Statement: Not Applicable.\\
Conflict of Interest: Not Applicable.\\
Clinical Trial: Not applicable.\\
Generative AI Declaration: Generative AI tools were used to assist with language editing and grammatical corrections. All mathematical results, proofs, and scientific content were developed and verified by the authors, who take full responsibility for the manuscript.

\end{document}